\documentclass[11pt,reqno]{amsart}
\usepackage[a4paper,margin=28mm,headheight=14pt]{geometry}
\usepackage{iftex}
\ifPDFTeX
  \usepackage[T1]{fontenc}
  \usepackage{lmodern,amssymb}
\else
  \usepackage{fontspec,unicode-math}

\fi
\usepackage{tikz}
\usepackage[hidelinks]{hyperref}
\hypersetup{pdftitle={A uniform sharp upper bound for the nodal measure of Robin eigenfunctions in C(1,1) domains},pdfauthor={}}
\numberwithin{equation}{section}
\newtheorem{theorem}{Theorem}[section]
\newtheorem{proposition}[theorem]{Proposition}
\newtheorem{lemma}[theorem]{Lemma}
\newcommand{\R}{\mathbb R}
\newcommand{\Ha}{\mathcal H}
\newcommand{\E}{\mathcal E}
\newcommand{\cL}{\mathcal L}
\newcommand{\dd}{\,\mathrm d}
\newcommand{\dv}{\operatorname{div}}
\newcommand{\dist}{\operatorname{dist}}
\newcommand{\norm}[1]{\lVert #1\rVert}
\newcommand{\Bplus}{B^+}

\allowdisplaybreaks[1]
\title[Robin nodal sets on $C^{1,1}$ domains]
{A uniform sharp upper bound for the nodal measure of Robin eigenfunctions in $C^{1,1}$ domains}
\author{Hairong Liu$^{1}$}\thanks{$^{1}$School of Mathematics and Statistics, Nanjing University of Science and Technology,  Nanjing 210094 P.R.China.
E-mail : hrliu@njust.edu.cn}

\author{Long Tian$^{2}$}\thanks{$^{2}$School of Mathematics and Statistics, Nanjing University of Science and Technology,  Nanjing 210094 P.R.China.
E-mail: tianlong19850812@163.com}

\author{Xiaoping Yang$^{3}$}\thanks{$^{3}$School of Mathematics,  Nanjing University, Nanjing 210093, P.R. China.
E-mail: xpyang@nju.edu.cn}

\date{}
\begin{document}
\begin{abstract}
We consider real Robin eigenfunctions $u$ satisfying
\begin{equation*}
  \begin{cases}
 -\Delta u=\lambda u\quad\text{in }\Omega,\\[2mm]
 \partial_\nu u+\mu u=0\quad\text{on }\partial\Omega,
  \end{cases}
\end{equation*}
where $\Omega\subset\R^n$ is a bounded connected domain with
$C^{1,1}$ boundary and $\mu>0$ is a constant.
We establish the sharp upper bound
\begin{equation*}
 \mathcal H^{n-1}\bigl(\{x\in\Omega:u(x)=0\}\bigr)
 \le C(n,\Omega)\sqrt{\lambda},
\end{equation*}
uniformly for all $\mu>0$.
A uniform bound of this order was previously known only for analytic domains. 
To our knowledge, it is new even for general \(C^\infty\) domains.

\end{abstract}

\maketitle

\section{The Robin problem and the main result}\label{sec:intro}

Let $\Omega\subset\R^n$ be a bounded connected domain, and let $\nu$ be its outer unit normal.
We consider the Robin eigenvalue problem
\begin{equation}\label{eq:robin}
  \begin{cases}
 -\Delta u=\lambda u\quad\text{in }\Omega,\\[2mm]
 \partial_\nu u+\mu u=0\quad\text{on }\partial\Omega,
  \end{cases}
\end{equation}
where $\mu>0$ is a constant.

Donnelly and Fefferman \cite{DF} proved the sharp two-sided $\sqrt\lambda$ bounds
for the nodal measure of Laplace eigenfunctions on closed real-analytic manifolds.
Lin \cite{Lin} obtained upper bounds in the analytic setting using frequency functions.
On closed smooth surfaces, Donnelly and Fefferman \cite{DFsurface} proved the upper
bound $C\lambda^{3/4}$, which Logunov and Malinnikova \cite{LM} improved to
$C\lambda^{3/4-\beta}$ for some universal $\beta\in(0,1/4)$.
In arbitrary dimensions, Hardt and Simon \cite{HS} obtained the upper bound
$C\lambda^{C\sqrt\lambda}$ on closed smooth manifolds.
Logunov \cite{Logunov} proved the polynomial upper bound $C\lambda^{\alpha(n)}$,
$\alpha(n)>1/2$, in dimensions $n\ge3$.

For compact real-analytic manifolds with analytic boundary, Donnelly and Fefferman
\cite{DFboundary} established two-sided bounds of order $\sqrt\lambda$ for
Dirichlet and Neumann eigenfunctions with sufficiently large eigenvalues.
Ariturk \cite{Ariturk} obtained lower bounds for Neumann eigenfunctions on smooth
compact manifolds with boundary and for Dirichlet eigenfunctions in low dimensions.
On bounded Euclidean domains, Logunov, Malinnikova, Nadirashvili and Nazarov
\cite{LMNN} proved the sharp $C\sqrt\lambda$ upper bound for the Dirichlet problem
under $C^1$ boundary regularity. Fazliani \cite{Faz} and Chen and Yang \cite{CY}
obtained corresponding bounds for the Neumann problem on $C^{1,1}$ domains.
For the Steklov problem, Decio \cite{Decio} proved an almost sharp upper bound
for the interior nodal measure on bounded $C^2$ domains.

For Robin eigenfunctions, Zhu \cite{Zhu} obtained the interior upper bound $C(\sqrt{\lambda}+\mu)$ 
for analytic domains and a polynomial bound $C(\sqrt{\lambda}+\mu)^{\beta(n)}$, $\beta(n)>1$, 
in the smooth case $n\ge3$, in the large-parameter regime. 
Liu, Tian and Yang \cite{LTY} proved a $C_\Omega\sqrt\lambda$ bound 
independent of $\mu$
for analytic domains. 
When the smooth boundary is piecewise analytic away 
from 
a finite union of codimension-two submanifolds of the ambient space, 
their upper bound is $C_\alpha(\sqrt\lambda+\mu^\alpha+\mu^{-c\alpha})$, $0<\alpha<1$.
Both estimates assume sufficiently large $\lambda$.
Li and Wang \cite{LW} proved quantitative boundary unique continuation on $C^{1,1}$ domains, 
including a vanishing-order estimate with favorable dependence on a constant Robin coefficient.

In this paper, we establish a uniform sharp upper bound for the nodal measure of
Robin eigenfunctions in $C^{1,1}$ domains.
\begin{theorem}\label{thm:main}
Suppose $n\ge2$ and $\partial\Omega\in C^{1,1}$. There exists $C=C(n,\Omega)>0$ such that,
for every $\mu>0$, every real nontrivial eigenfunction $u\in H^1(\Omega)$
of \eqref{eq:robin} with eigenvalue $\lambda$ satisfies
\begin{equation}\label{eq:bound}
 \Ha^{n-1}(\{x\in\Omega:u(x)=0\})\le C\sqrt\lambda .
\end{equation}
\end{theorem}


We establish doubling estimates uniform in $\mu$ by reflecting the harmonic lift
in Section~\ref{sec:freq}. We develop the boundary-cube subdivision argument
in Section~\ref{sec:cubes}. Finally, we combine these estimates to prove the nodal
measure bound in Section~\ref{sec:measure}.

\section{Reflection and doubling for arbitrary centers}\label{sec:freq}

Set $d=n+1$, $D=\Omega\times\R$, and let
\begin{equation}\label{eq:lift}
 h(x,t)=e^{\sqrt\lambda\,t}u(x).
\end{equation}
Then
\begin{equation}\label{lift}
 \begin{cases}
  \Delta h=0 & \text{in }D,\\[2mm]
  \partial_\nu h=-\mu h & \text{on }\partial D.
 \end{cases}
\end{equation}

\vspace{2mm}

\begin{figure}[htbp]
\centering
\begin{tikzpicture}[x=1cm,y=1cm,font=\footnotesize,
  ball/.style={black!80,line width=.65pt},
  plane/.style={black!60,densely dashed,line width=.55pt},
  chord/.style={teal!75!black,line width=1.25pt},
  measure/.style={black!80,line width=.5pt}]
  \foreach \cx in {0,3.55,7.1,10.45}{
    \draw[ball] (\cx,0) circle[radius=1.15];
    \fill (\cx,0) circle[radius=1.35pt];
  }
  \begin{scope}
    \draw[plane] (-1.50,0)--(1.50,0);
    \draw[chord] (-1.15,0)--(1.15,0);
    \foreach \x in {-1.15,1.15}\fill[teal!75!black] (\x,0) circle[radius=1.7pt];
    \fill (0,0) circle[radius=1.35pt];
    \node[above=1pt] at (0,0) {\(0\)};
    \node at (0,-1.83) {\(a=0\)};
  \end{scope}
  \begin{scope}[shift={(3.55,0)}]
    \draw[plane] (-1.50,-.69)--(1.50,-.69);
    \draw[chord] (-.92,-.69)--(.92,-.69);
    \draw[measure] (0,0)--(0,-.69) (0,0)--(.92,-.69);
    \draw[measure] (0,-.55)--(.14,-.55)--(.14,-.69);
    \foreach \x in {-.92,.92}\fill[teal!75!black] (\x,-.69) circle[radius=1.7pt];
    \node[above left,inner sep=1.8pt] at (0,0) {\(0\)};
    \node[left,inner sep=2pt] at (0,-.32) {\(|a|\)};
    \node[above right,inner sep=1pt] at (.49,-.36) {\(r\)};
    \node[below,inner sep=1pt] at (.46,-.69) {\(\rho\)};
    \node[right,inner sep=1.5pt] at (1.48,-.69) {\(\Pi\)};
    \node at (0,-1.83) {\(0<|a|<r\)};
  \end{scope}
  \begin{scope}[shift={(7.1,0)}]
    \draw[plane] (-1.50,-1.15)--(1.50,-1.15);
    \fill[teal!75!black] (0,-1.15) circle[radius=1.7pt];
    \node at (0,-1.83) {\(|a|=r\)};
  \end{scope}
  \begin{scope}[shift={(10.45,0)}]
    \draw[plane] (-1.50,-1.42)--(1.50,-1.42);
    \node at (0,-1.83) {\(|a|>r\)};
  \end{scope}
\end{tikzpicture}
\caption{Cross-sections of \(B_r\) and \(\Pi\) for \(a=0\), \(0<|a|<r\),
\(|a|=r\), and \(|a|>r\) (left to right). Solid segments represent \(\Sigma_r\).}
\label{fig:robin-disk}
\end{figure}
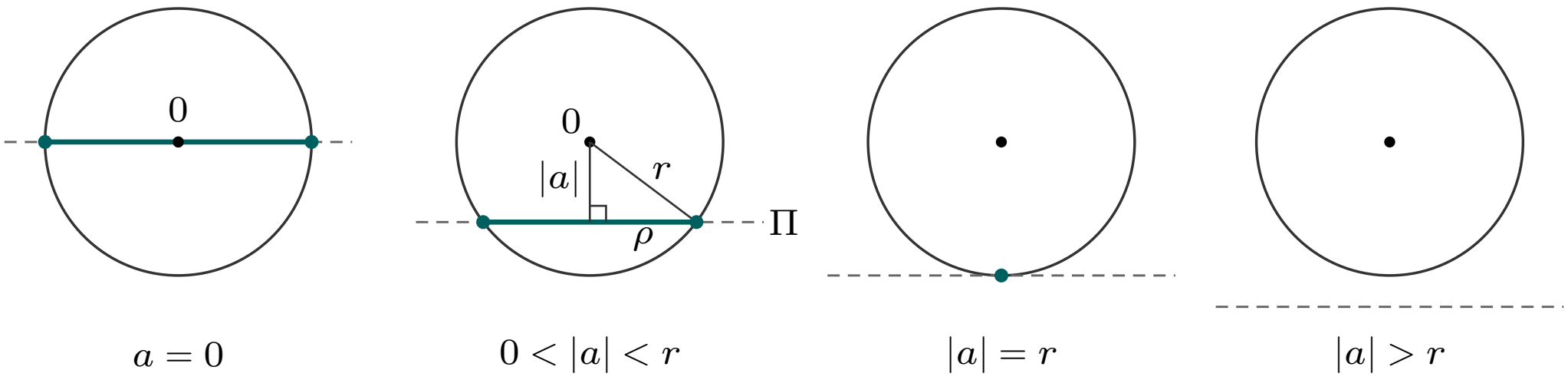

To illustrate our main idea, we first suppose that a piece of \(\partial D\) is a plane.
Let 
\(y=(z,s)\in\R^{d-1}\times\R\), with \(s>0\) inside \(D\).
The outward unit normal is \(-e_d\), so the boundary condition becomes \(h_s(z,0)=\mu h(z,0)\).
The even extension \(w(z,s)=h(z,|s|)\) is harmonic on each side and satisfies
\begin{equation*}
 w_s(z,0^+)=\mu w(z,0),\qquad w_s(z,0^-)=-\mu w(z,0).
\end{equation*}
Fix any center \(p=(p',p_d)\) in the reflected patch and translate by
\(y=p+Y\). Set 
\begin{equation*}v(Y)=w(p+Y).
\end{equation*}
Under this translation, the boundary plane \(s=0\) is represented by
\begin{equation*}
 \Pi=\{Y_d=a\},\qquad a=-p_d,\qquad \dist(0,\Pi)=|a|.
\end{equation*}
Let  \(B_r=B_{\R^d}(0,r)\), \(S_r=\partial B_r\), and
\(\Sigma_r=B_r\cap\Pi\). For \(r>|a|\), \(\Sigma_r\) is a
\((d-1)\)-dimensional disk with radius \(\rho=\sqrt{r^2-a^2}\) and
boundary \(L_r=S_r\cap\Pi\) in \(\Pi\), as in Figure~\ref{fig:robin-disk}.

For any ball \(B_r\) contained in the reflected neighborhood, define
\begin{equation*}
 H(r)=\int_{S_r}v^2,\qquad
 E(r)=\int_{B_r}|\nabla v|^2+2\mu\int_{\Sigma_r}v^2.
\end{equation*}
We define the frequency function by
\begin{equation*}
 N(r)=\frac{rE(r)}{H(r)}.
\end{equation*}
It is worth pointing out that the classical frequency function was first introduced
by Almgren \cite{Almgren} for harmonic functions.
Lin \cite{Lin} used frequency functions to study nodal sets
of solutions to elliptic and parabolic equations.
Garofalo and Lin \cite{GL1,GL2} used frequency functions to prove unique continuation
for solutions of uniformly elliptic equations with Lipschitz coefficients.

Integration by parts on the two sides gives
\begin{equation*}
 E(r)=\int_{S_r}v v_r,
\end{equation*}
and 
 \begin{equation}\label{H}
   H'(r)=\frac{d-1}{r}H(r)+2E(r).
\end{equation}
It is worth noting that, for \(a=0\), this frequency reduces to a special case studied by Danielli and Ognibene \cite{DO}.

We next compute \(E'\) for balls with arbitrary centers using the radial
\emph{Rellich identity} on each side of \(\Pi\). We define the vector field
\begin{equation*}
 V_0=Y|\nabla v|^2-2(Y\cdot\nabla v)\nabla v.
\end{equation*}
A direct computation gives
\begin{equation*}
 \dv V_0=(d-2)|\nabla v|^2-2(Y\cdot\nabla v)\Delta v .
\end{equation*}
On \(S_r\), the outward unit normal is \(Y/r\), so 
\begin{equation*}
 V_0\cdot\frac{Y}{r}=r\bigl(|\nabla v|^2-2v_r^2\bigr).
\end{equation*}

Suppose \(r>|a|\), so that \(\Sigma_r\) is a nondegenerate disk and \(\rho(r)>0\).
Let \(v^+\) and \(v^-\) denote the restrictions of \(v\)
to \(Y_d>a\) and \(Y_d<a\), respectively. On \(\Pi\), define the common
tangential gradient by
\begin{equation*}
 g=\nabla'v^+=\nabla'v^-.
\end{equation*}
Here \(\nabla'\) denotes differentiation with respect to the tangential variables \(Y'\).
The Robin condition and even reflection give the following one-sided derivatives
in the \(Y_d\)-direction:
\begin{equation*}
 \begin{aligned}
  h_+&=\left.\partial_{Y_d}v^+\right|_\Pi=\mu v,\\
  h_-&=\left.\partial_{Y_d}v^-\right|_\Pi=-\mu v,
 \end{aligned}
\end{equation*}
where \(v\) denotes the common trace on \(\Pi\). Since \(Y_d=a\),
\begin{equation*}
 (V_0)_d^\pm=a(|g|^2-h_\pm^2)-2h_\pm Y'\cdot g,\qquad
 (V_0)_d^--(V_0)_d^+=2\mu Y'\cdot\nabla'(v^2).
\end{equation*}
Integrating \(\dv V_0\) on the two sides and using
the outward normal \(Y'/\rho\) of the disk gives, for almost every \(r>|a|\),
\begin{equation}\label{eq:flat-rellich}
\begin{aligned}
 r\int_{S_r}(|\nabla v|^2-2v_r^2)
 &=(d-2)\int_{B_r}|\nabla v|^2-2\mu\int_{\Sigma_r}Y'\cdot\nabla'(v^2)\\
 &=(d-2)\int_{B_r}|\nabla v|^2
   +2\mu(d-1)\int_{\Sigma_r}v^2-2\mu\rho\int_{L_r}v^2 .
\end{aligned}
\end{equation}
Differentiating \(E(r)\) with respect to \(r\) gives, for almost every \(r>|a|\),
\begin{equation*}
 E'(r)=\int_{S_r}|\nabla v|^2+2\mu\rho'(r)\int_{L_r}v^2.
\end{equation*}
Moreover, for \(r>|a|\),
\begin{equation*}
 r\rho'(r)-\rho(r)=\frac{a^2}{\rho}\ge0.
\end{equation*}
Substituting \eqref{eq:flat-rellich} into  \(E'(r)\)
and using the definition of \(E(r)\), we obtain, for almost every \(r>|a|\),
\begin{equation}\label{E}
\begin{aligned}
 E'(r)
 &=2\int_{S_r}v_r^2+\frac{d-2}{r}\int_{B_r}|\nabla v|^2
   +\frac{2\mu(d-1)}{r}\int_{\Sigma_r}v^2
+2\mu\left(\rho'(r)-\frac{\rho}{r}\right)\int_{L_r}v^2 \\
 &=\frac{d-2}{r}E(r)+2\int_{S_r}v_r^2
   +\frac{2\mu}{r}\int_{\Sigma_r}v^2
   +\frac{2\mu a^2}{r\rho}\int_{L_r}v^2.
\end{aligned}
\end{equation}
Combining \eqref{H} and \eqref{E}, we obtain the following formula for almost every \(r>|a|\):
 \begin{equation}
 N'(r)=\frac{2r}{H(r)}\int_{S_r}
            \left(v_r-\frac{N(r)}r\,v\right)^2
        +\frac{2\mu}{H(r)}\int_{\Sigma_r}v^2
        +\frac{2\mu a^2}{\rho\,H(r)}\int_{L_r}v^2 \ \ge 0 .
 \end{equation}

For \(a=0\), the formula reduces to
\begin{equation*}
 N'(r)=\frac{2r}{H(r)}\int_{S_r}
 \left(v_r-\frac{N(r)}r v\right)^2
 +\frac{2\mu}{H(r)}\int_{\Sigma_r}v^2\ge0
 \qquad\text{for a.e. }r>0.
\end{equation*}
For \(0<r<|a|\), we have \(\Sigma_r=\varnothing\) and \(\Delta v=0\) in \(B_r\), so
\begin{equation*}
 N'(r)=\frac{2r}{H(r)}\int_{S_r}
 \left(v_r-\frac{N(r)}r v\right)^2\ge0
 \qquad\text{for a.e. }0<r<|a|.
\end{equation*}
At \(r_*=|a|>0\), continuity of \(E\) and \(H\), with \(H(r_*)>0\), gives
\begin{equation*}
 \lim_{r\to r_*^-}N(r)=N(r_*)=\lim_{r\to r_*^+}N(r).
\end{equation*}
Consequently,
\begin{equation*}
 N(r_1)\le N(r_2),\qquad 0<r_1<r_2.
\end{equation*}

\vspace{2mm}
We now consider the case of a general $C^{1,1}$ domain.

Write \(y=(z,s)\).
Let \(\Gamma(z)\) be a local \(C^{1,1}\) parametrization of \(\partial D\).
Let \(n_{\rm in}(z)\) be the inward unit normal at \(\Gamma(z)\).
We construct a \(C^{1,1}\) coordinate map \(\Phi\) satisfying
\(\partial_s\Phi(z,0)=n_{\rm in}(z)\). The transformed coefficients are Lipschitz.
See \cite{LW} and \cite{Faz} for related constructions.
Extend \(n_{\rm in}\) to a Lipschitz map on \(\R^{d-1}\).

We define 
\begin{equation*}
 n_s=\eta_s*n_{\rm in},\qquad \Phi(z,s)=\Phi(z,0)+s n_s(z)\quad(s>0),
 \qquad \Phi(z,0)=\Gamma(z),
\end{equation*}
where \(\eta_s(z)=s^{1-d}\eta(\frac{z}{s})\) and \(\eta\) is a  mollifier.
For \(s>0\) and \(k=1,2\),
\begin{equation*}
\begin{aligned}
 \int_{\R^{d-1}}D_{z,s}^k\eta_s(z)\dd z&=0,\qquad 
 \int_{\R^{d-1}}|z|\,|D_{z,s}^k\eta_s(z)|\dd z&\le Cs^{1-k}.
\end{aligned}
\end{equation*}
These identities and bounds yield
\begin{equation*}
 |n_s-n_{\rm in}|\le Cs,\qquad |D_{z,s}n_s|+s|D^2_{z,s}n_s|\le C .
\end{equation*}
Thus \(\Phi\) is \(C^{1,1}\) up to the plane, and
\(D\Phi(z,0)=(D\Gamma(z),n_{\rm in}(z))\) is invertible.
For \(s<0\), set \(\Phi(z,s)=\Gamma(z)+s n_{|s|}(z)\).
Then \(\Phi\) is a local \(C^{1,1}\) change of coordinates mapping \(s>0\) into \(D\).

Let \(U\) be a coordinate neighborhood symmetric about \(s=0\).
On \(U\cap\{s>0\}\), we set \(v=h\circ\Phi\) and
\begin{equation*}
 G=D\Phi^T D\Phi,\qquad A=\sqrt{\det G}\,G^{-1},\qquad
 b(z)=\sqrt{\det(D\Gamma^T D\Gamma)} .
\end{equation*}
Both \(A\) and \(b\) are Lipschitz. The matrix \(A\) is symmetric and uniformly elliptic,
and \(0<b_0\le b\le b_1\). Orthogonality gives
\begin{equation*}
 G_{d\alpha}=A_{d\alpha}=0\qquad(s=0,\ \alpha<d).
\end{equation*}
For \(s>0\), we define
\begin{equation*}
 J=\operatorname{diag}(I_{d-1},-1),\qquad
 v(z,-s)=v(z,s),\qquad A(z,-s)=J A(z,s)J .
\end{equation*}

Recalling \eqref{lift} and \(v=h\circ\Phi\), we obtain the weak formulation
\begin{equation}\label{v}
 \int_{U\cap\{s>0\}} A\nabla v\cdot\nabla\phi
 +\mu\int_{U\cap\{s=0\}} b v\phi=0
\end{equation}
for every test function \(\phi\in C_c^\infty(U)\).

Write \(\Pi_0=\{s=0\}\).
For \(\psi\in C_c^\infty(U)\), take
\(\phi(z,s)=\psi(z,s)+\psi(z,-s)\) in \eqref{v}.
Using \(s\mapsto -s\), \(\phi(z,0)=2\psi(z,0)\), and density, we obtain
\begin{equation}\label{eq:double}
 \int_U A\nabla v\cdot\nabla\psi+2\mu\int_{\Pi_0\cap U} b v\psi=0
 \qquad(\psi\in H^1_c(U)).
\end{equation}

The boundary condition and reflection give
\begin{equation*}
 e_d\cdot(A\nabla v)^\pm=\pm\mu bv\qquad\text{on }\Pi_0.
\end{equation*}

Fix \(p\in U\) and denote the coefficients in the \(y\)-coordinates by \(A_y,b_y\).
Set \(y=p+KY\), where \(K\) satisfies
\begin{equation*}
 KK^T=A_y(p),\qquad K^Te_d=\sigma e_d,\qquad \sigma=|K^Te_d|>0.
\end{equation*}
Then
\begin{equation*}
 \mathcal E_p(r)=p+A_y(p)^{1/2}B(0,r)=p+KB_r,\qquad
 s=p_d+\sigma Y_d,\qquad
 \Pi=\{Y_d=a\},\quad a=-p_d/\sigma,
\end{equation*}
where \(B_r=B(0,r)\) is a Euclidean ball in the \(Y\)-coordinates.
The volume and surface Jacobians are
\begin{equation*}
\begin{aligned}
 J_{\rm vol}&=|\det K|,\\
 J_{\Pi}&=|\det K|\,|K^{-T}e_d|=\frac{|\det K|}{\sigma}.
\end{aligned}
\end{equation*}
Dividing by \(J_{\rm vol}\) gives
\begin{equation*}
\begin{aligned}
 A(Y)&=K^{-1}A_y(p+KY)K^{-T},\qquad A(0)=I,\\
 b(Y)&=\sigma^{-1}b_y(p+KY)\qquad(Y\in\Pi).
\end{aligned}
\end{equation*}
We retain the notation $v$ for the pullback under $Y\mapsto p+KY$.
Using \(K^{-T}e_d=e_d/\sigma\), we obtain
\begin{equation*}
 (A\nabla v)_d^\pm=\pm\mu bv\qquad\text{on }\Pi.
\end{equation*}
Uniform ellipticity gives
\begin{equation*}
 \norm{K}+\norm{K^{-1}}+\sigma^{-1}\le C.
\end{equation*}

For \(Y\ne0\), define
\begin{equation*}
\begin{aligned}
 \theta&=\frac{Y}{|Y|},\qquad \gamma=\theta\cdot A\theta,\\
 e&=\nabla v\cdot A\nabla v,\\
 q&=\theta\cdot A\nabla v.
\end{aligned}
\end{equation*}
On \(S_r=\partial B_r\), \(q\) is the outward conormal derivative.
Let
\begin{equation*}
\begin{aligned}
 H(r)&=\int_{S_r}\gamma v^2,\\
 E(r)&=\int_{B_r}e+2\mu\int_{\Sigma_r}bv^2,
\end{aligned}
\end{equation*}
where \(\Sigma_r=B_r\cap\Pi\).
We define the frequency function by
\begin{equation*}
 N(r)=\frac{rE(r)}{H(r)}.
\end{equation*}

We now prove our key estimate: almost monotonicity of the frequency function, uniformly in \(\mu\).

\begin{proposition}\label{pr:freq}
There exist \(r_0,C>0\), depending only on $n$, the ellipticity constants
and the chart bounds, such that the following holds. Let \(p\) be any center
and let \(0<R\le r_0\) be such that \(\overline{\mathcal E_p(R)}\)
lies in its chart. For the nontrivial reflected lift,
\begin{equation*}
 r\longmapsto e^{Cr}N(r)
 \quad\text{is nondecreasing on }(0,R).
\end{equation*}
The constants are independent of \(p,a,\mu\).
\end{proposition}

\begin{proof}
\emph{Step 1. Energy and height.}
Test \eqref{eq:double} with $\psi=v\eta_\varepsilon$, where
$\eta_\varepsilon\in C_c^\infty(B_{r+\varepsilon})$ is a radial cutoff
equal to $1$ on $B_r$.
Letting \(\varepsilon\rightarrow0\) gives
\begin{equation*}
 E(r)=\int_{S_r}vq\qquad\text{for a.e. }r.
\end{equation*}
Moreover, $H(r)>0$ for every $0<r<R$. Otherwise, the zero extension of
$v|_{B_r}$ is an admissible test in \eqref{eq:double}; it gives $E(r)=0$
and hence $v=0$ in $B_r$, contradicting unique continuation for the harmonic lift $h$.

Normalization, Lipschitz continuity and ellipticity give
\begin{equation*}
 |A(Y)-I|\le C|Y|,\qquad 0<c\le\gamma\le C.
\end{equation*}
For \(Y\ne0\),
\begin{equation*}
\begin{aligned}
 \partial_j\theta&=\frac{e_j-\theta_j\theta}{|Y|},\\
 \partial_j\gamma
 &=\theta\cdot(\partial_jA)\theta
   +2\partial_j\theta\cdot(A-I)\theta=O(1).
\end{aligned}
\end{equation*}
Define the tangential vector field
\begin{equation*}
 \tau=A\theta-\gamma\theta
      =(I-\theta\otimes\theta)(A-I)\theta.
\end{equation*}
On \(S_r\),
\begin{equation*}
 \tau\cdot\theta=0,\qquad |\tau|\le Cr,\qquad
 |\dv_{S_r}\tau|\le C,
\end{equation*}
and
\begin{equation*}
 q=\gamma v_r+\tau\cdot\nabla_{S_r}v.
\end{equation*}
Differentiating \(H(r)\) and integrating by parts on \(S_r\), we obtain
\begin{equation}\label{eq:Hprime}
H'(r)=\frac{d-1}{r}H(r)+2E(r)+R_H(r),
\end{equation}
where \begin{equation}
 R_H(r)=\int_{S_r}(\partial_r\gamma+\dv_{S_r}\tau)v^2,\qquad 
 |R_H(r)|\le CH(r).
\end{equation}

\emph{Step 2. The Rellich identity.}
Define
\begin{equation*}
 X=\frac{AY}{\gamma},\qquad
 P=A\nabla v,\qquad
 V=Xe-2(X\cdot\nabla v)P,
\end{equation*}
and set \(\gamma(0)=1\), \(X(0)=0\). Then
\begin{equation*}
X\cdot\theta=|Y|,\qquad 
 X-Y=\frac{(A-\gamma I)Y}{\gamma}=O(|Y|^2),\qquad 
 DX=I+O(|Y|).
\end{equation*}

The Rellich identity \cite{PW,LW} gives
\begin{equation*}
\dv V=(\dv X)e+X_k(\partial_kA_{ij})v_iv_j
 -2P_i(\partial_iX_j)v_j-2(X\cdot\nabla v)\dv P.
\end{equation*}
Here \(v_i=\partial_i v\), and repeated indices are summed.
On each side of \(\Pi\), \(\dv P=0\). Hence
\begin{equation*}
 \dv V=(d-2)e+R,\qquad |R(Y)|\le C|Y|e(Y).
\end{equation*}
On \(S_r\),
\begin{equation*}
 X\cdot\nabla v=\frac{rq}{\gamma},
 \qquad
 V\cdot\theta=r\left(e-\frac{2q^2}{\gamma}\right).
\end{equation*}

\emph{Step 3. Interface terms.}
Assume \(r>|a|\). On \(\Pi\), write
\begin{equation*}
 A=\begin{pmatrix}A'&c\\c^T&\alpha\end{pmatrix},
\end{equation*}
and define
\begin{equation*}
\begin{aligned}
 g&=\nabla'v^+=\nabla'v^-,\\
 j_\pm&=P_d^\pm=\pm\mu bv,\\
 T&=X'-\frac{X_d}{\alpha}c.
\end{aligned}
\end{equation*}
Using
\begin{equation*}
 \partial_dv^\pm=\frac{j_\pm-c\cdot g}{\alpha},
\end{equation*}
we compute
\begin{equation*}
 e^\pm=g^T\left(A'-\frac{cc^T}{\alpha}\right)g
        +\frac{j_\pm^2}{\alpha},
\end{equation*}
        and 
        \begin{equation*}
 X\cdot\nabla v^\pm=T\cdot g+\frac{X_d}{\alpha}j_\pm.
\end{equation*}
Thus \(j_+^2=j_-^2\) and \(e^+=e^-\).
The interface contribution is
\begin{align*}
 V_d^--V_d^+
 &=X_d(e^--e^+)
   +2\big[(X\cdot\nabla v^+)j_+-(X\cdot\nabla v^-)j_-\big]\\
 &=2(T\cdot g)(j_+-j_-)\\
 &=2\mu b\,T\cdot\nabla'(v^2).
\end{align*}
The outward normal to \(L_r\) within \(\Pi\) is \(Y'/\rho\).
The divergence theorem and integration by parts on \(\Sigma_r\) give,
for almost every \(r>|a|\),
\begin{equation}\label{eq:rel}
\begin{aligned}
 r\int_{S_r}\left(e-\frac{2q^2}{\gamma}\right)
 ={}&(d-2)\int_{B_r}e+2\mu\int_{\Sigma_r}\dv'(bT)v^2\\
 &-\frac{2\mu}{\rho}\int_{L_r}bv^2\,T\cdot Y'+R_B(r),
\end{aligned}
\end{equation}
where
\begin{equation*}
 R_B(r)=\int_{B_r}R,\qquad |R_B(r)|\le Cr\int_{B_r}e.
\end{equation*}

\emph{Step 4. The sign of the edge term.}
For \(r>|a|\), \(\rho(r)>0\). On \(\Sigma_r\), the coefficient bounds imply
\begin{equation*}
 |c|\le Cr,\qquad \alpha\ge c_0>0,\qquad
 |D'(c/\alpha)|\le C.
\end{equation*}
Differentiating \(T\) tangentially gives
\begin{equation*}
 T-Y'=O(r^2),\qquad 
 D'T-I_{d-1}=O(r),\qquad 
 \big|\dv'(bT)-(d-1)b\big|\le Crb.
\end{equation*}
We also use
\begin{equation*}
 |T|\le Cr,\qquad |D'b|\le C,\qquad b\ge b_0.
\end{equation*}
Since \(\rho'(r)=\frac{r}{\rho}\), differentiation of \(E(r)\) gives
\begin{equation*}
 E'(r)=\int_{S_r}e+\frac{2\mu r}{\rho}\int_{L_r}bv^2
 \qquad\text{for a.e. }r>|a|.
\end{equation*}
On \(L_r\),
\begin{equation*}
 X\cdot Y=r^2,\qquad Y_d=a,\qquad (AY)_d=c\cdot Y'+\alpha a.
\end{equation*}
These identities give
\begin{equation}\label{eq:square}
 r^2-T\cdot Y'
 =X_d\left(a+\frac{c\cdot Y'}{\alpha}\right)
 =\frac{\big((AY)_d\big)^2}{\gamma\alpha}\ge0.
\end{equation}
For \(A=I\), this equals \(a^2\).
Substituting \eqref{eq:rel} and \eqref{eq:square} into \(E'(r)\), we obtain,
for almost every \(r>|a|\),
\begin{equation*}
 E'(r)=\frac{d-2}{r}E(r)+2\int_{S_r}\frac{q^2}{\gamma}
          +\frac{2\mu}{r}\int_{\Sigma_r}bv^2
 +\frac{2\mu}{r\rho}\int_{L_r}bv^2
       \frac{\big((AY)_d\big)^2}{\gamma\alpha}
   +\frac{R_E(r)}r,
\end{equation*}
where
\begin{equation*}
 R_E(r)=R_B(r)+2\mu\int_{\Sigma_r}
       \big[\dv'(bT)-(d-1)b\big]v^2,\qquad
 |R_E(r)|\le CrE(r).
\end{equation*}
For \(0<r<|a|\), the same identity holds without interface terms, and \(R_E=R_B\).
In both cases,
\begin{equation}\label{eq:Eprime}
 E'(r)\ge\left(\frac{d-2}{r}-C\right)E(r)
          +2\int_{S_r}\frac{q^2}{\gamma}.
\end{equation}
Using \(E(r)=\int_{S_r}vq\), \eqref{eq:Hprime} and \eqref{eq:Eprime},
we obtain
\begin{equation*}
\begin{aligned}
 N'(r)
 &=\frac{E(r)}{H(r)}+\frac{rE'(r)}{H(r)}
   -\frac{rE(r)H'(r)}{H(r)^2}\\
 &\ge-CN(r)+\frac{2r}{H(r)}
       \left(\int_{S_r}\frac{q^2}{\gamma}-\frac{E(r)^2}{H(r)}\right)\\
 &=-CN(r)+\frac{2r}{H(r)}\int_{S_r}\frac1\gamma
       \left(q-\frac{E(r)}{H(r)}\gamma v\right)^2.
\end{aligned}
\end{equation*}
The error bounds are uniform in \(\mu\), since
\begin{equation*}
 \int_{B_r}e\le E(r),\qquad
 2\mu\int_{\Sigma_r}bv^2\le E(r).
\end{equation*}

\emph{Step 5. Weak solutions and first contact.}
For \(i<d\), define tangential translations and difference quotients by
\begin{equation*}
 f_h(Y)=f(Y+he_i),\qquad
 \delta_hf=\frac{f_h-f}{h}.
\end{equation*}
Choose \(\zeta\in C_c^\infty(U_1)\) in a slightly larger normalized
neighborhood \(U_1\). Test \eqref{eq:double} with
\begin{equation*}
 -\delta_{-h}(\zeta^2\delta_hv).
\end{equation*}
Tangential translations preserve \(\Pi\), and
\begin{equation*}
\begin{aligned}
 \delta_h(A\nabla v)&=A_h\nabla\delta_hv+(\delta_hA)\nabla v,\\
 \delta_h(bv)&=b_h\delta_hv+(\delta_hb)v.
\end{aligned}
\end{equation*}
Ellipticity, \(b_h\ge b_0\), and Young's inequality control the mixed terms.
For sufficiently small \(|h|\),
\begin{equation*}
 \norm{\delta_hv}_{L^2(\operatorname{supp}\zeta)}
 \le\norm{\nabla v}_{L^2(U_1)}.
\end{equation*}
It follows that
\begin{equation*}
 \int\zeta^2|\nabla\delta_hv|^2
 +\mu\int_\Pi\zeta^2|\delta_hv|^2
 \le C_\zeta\left(\int_{U_1}|\nabla v|^2
          +\mu\int_{\Pi\cap U_1}bv^2\right).
\end{equation*}
Thus all second derivatives with a tangential index belong locally to \(L^2\).
On each side, the equation gives
\begin{equation*}
 A_{dd}\partial_{dd}v
 =-\sum_{(i,j)\ne(d,d)}A_{ij}\partial_{ij}v
  -\sum_{i,j}(\partial_iA_{ij})\partial_jv\in L^2_{\rm loc}.
\end{equation*}
Indeed, the divergence equation gives
\(\partial_d(A_{dd}\partial_dv)\in L^2_{\rm loc}\), and \(A_{dd}^{-1}\)
is Lipschitz. Hence \(v^\pm\) are locally \(H^2\) up to \(\Pi\),
\(V^\pm\) are locally \(W^{1,1}\) there, and
\begin{equation*}
 bv^2\in W^{1,1}_{\rm loc}(\Pi).
\end{equation*}
The divergence theorem and the preceding boundary identities therefore hold
for almost every radius.

Since \(v\in H^1_{\rm loc}\) and \(A\) is Lipschitz, integration in polar coordinates yields
\begin{equation*}
 H(r),\quad \int_{B_r}e
 \ \in AC_{\rm loc}((0,R)).
\end{equation*}
Here \(AC_{\rm loc}\) denotes the class of locally absolutely continuous functions.
For \(r>|a|\), polar integration in \(\Pi\) gives
\begin{equation*}
 \int_{\Sigma_r}bv^2
 =\int_{|a|}^r\frac{t}{\sqrt{t^2-a^2}}
     \left(\int_{L_t}bv^2\right)\dd t.
\end{equation*}
The substitution \(\xi=\sqrt{t^2-a^2}\) shows that the density is integrable
down to \(t=|a|\). Also,
\begin{equation*}
 \int_{\Sigma_r}bv^2=0\qquad(0<r<|a|).
\end{equation*}
Hence
\begin{equation*}
 E(r),\quad N(r)\in AC_{\rm loc}((0,R)).
\end{equation*}
Finally,
\begin{equation*}
 \frac{\mathrm d}{\mathrm dr}\bigl(e^{Cr}N(r)\bigr)
 =e^{Cr}\bigl(N'(r)+CN(r)\bigr)\ge0
 \qquad\text{for a.e. }r\in(0,R).
\end{equation*}
This completes the proof.
\end{proof}

For each center $p$, let $H_p(r)$ and $N_p(r)$ denote the height and frequency
in the normalized coordinates centered at $p$. Set
\begin{align*}
 M_p(r)&=\operatorname*{ess\,sup}_{\E_p(r)}|v|,\\
 D_p(r)&=\log\frac{M_p(2r)}{M_p(r)},\\
 S_p(r)&=\big(r^{1-d}H_p(r)\big)^{1/2}.
\end{align*}
We call $D_p(r)$ the doubling index.

\begin{lemma}\label{lem:local-doubling}
Assume that the outer balls and ellipsoids in the following estimates lie
in a single chart and have radii less than $r_0$ from
Proposition~\ref{pr:freq}. There are constants $C,c>0$ and
$0<\vartheta<1$, depending only on $n$, the ellipticity constants and
the chart bounds, such that
\begin{align}
 C^{-1}S_p(r)&\le M_p(r)\le C S_p(2r), \label{eq:SM}\\
 D_p(r)&\le C(1+N_p(4r)), \label{eq:DfromN}\\
 \log\frac{M_p(R)}{M_p(s)}
   &\ge\big(cD_p(r)-C\big)\log\frac{R}{2s}-C
                          &&(4r\le s,\ 2s<R), \label{eq:power}\\
 M_p(2r)&\le C M_p(r)^\vartheta M_p(8r)^{1-\vartheta}. \label{eq:three}
\end{align}
The three-ball inequality \eqref{eq:three} also holds for arbitrary
solutions of $\dv(A\nabla g)=0$.
Here $M_p$ is defined using $g$ in place of $v$.
\end{lemma}

\begin{proof}
We test \eqref{eq:double} with $\eta^2|v|^{q-2}v$, $q\ge2$, using
truncations, and discard the nonnegative Robin term. Moser iteration gives
\begin{equation}\label{eq:moser}
 M_p(r)^2\le C r^{-d}\int_{\E_p(2r)}v^2.
\end{equation}
By \eqref{eq:Hprime},
\begin{equation}\label{eq:logS}
 \frac{\mathrm d}{\mathrm dr}\log S_p(r)=\frac{N_p(r)}r+O(1).
\end{equation}
Since $N_p(r)\ge0$, \eqref{eq:logS} and integration in polar coordinates give
\begin{equation*}
 r^{-d}\int_{\E_p(2r)}v^2
 \le Cr^{-d}\int_0^{2r}t^{d-1}S_p(t)^2\dd t
 \le CS_p(2r)^2.
\end{equation*}
Together with \eqref{eq:moser} and $H_p(r)\le Cr^{d-1}M_p(r)^2$,
this proves \eqref{eq:SM}.
Integrating \eqref{eq:logS} and using almost monotonicity gives
\begin{equation*}
 D_p(r)\le C+\log\frac{S_p(4r)}{S_p(r)}
          \le C\bigl(1+N_p(4r)\bigr),
\end{equation*}
which proves \eqref{eq:DfromN}. For $4r\le s$ and $2s<R$,
\begin{equation*}
 N_p(t)\ge e^{-Cr_0}N_p(4r)\qquad(2s\le t\le R).
\end{equation*}
Integrating \eqref{eq:logS} over $[2s,R]$ and using \eqref{eq:SM} and
\eqref{eq:DfromN} proves \eqref{eq:power}. Similarly, integration over
$[r,4r]$ and $[4r,8r]$ gives
\begin{equation*}
 \log\frac{S_p(4r)}{S_p(r)}
 \le C\left(1+\log\frac{S_p(8r)}{S_p(4r)}\right).
\end{equation*}
Combining this estimate with \eqref{eq:SM} proves \eqref{eq:three}.
For $g$, the same proof applies without interface terms, first to
$g+\varepsilon$ with $g(p)+\varepsilon\ne0$, then by letting
$\varepsilon\to0$.
The same argument applies to other fixed enlargement factors with
a sufficiently large outer-to-inner ratio; the constants may depend on these factors.
\end{proof}

We form the doubled cylinder by gluing two copies of $\overline D$ along
$\partial D$ and give $h$ the same values on both copies.
Let $d_*$ be the length metric induced by the Euclidean metrics on the two copies.
In interior coordinate neighborhoods, we take $A=I$ and omit the interface terms.

\begin{proposition}\label{pr:global}
In a finite collection of smaller boundary and interior coordinate neighborhoods
covering a fixed neighborhood of the doubled slab $|t|\le1$, there exist
$r_1,C>0$, depending only on $n,\Omega$, such that, for every center $p$ in these smaller neighborhoods,
\begin{equation}\label{eq:global}
 D_p(r)\le C(1+\sqrt\lambda),\qquad 0<r\le r_1.
\end{equation}
\end{proposition}
\begin{proof}
\noindent\emph{Step 1. Reduction to a fixed radius.}
Let \(\mathcal K\) be the compact connected slab \(|t|\le 3/2\) in the
doubled cylinder. Cover $\mathcal K$ by finitely many coordinate neighborhoods
$U_\alpha^0\Subset U_\alpha$ and choose $0<R<r_0$ such that
\begin{equation*}
 \overline{\E_p(R)}\subset U_\alpha\cap\{|t|<3\}
 \qquad(p\in\mathcal K\cap U_\alpha^0).
\end{equation*}
Taking \(s=\frac{R}{8}\) in \eqref{eq:power} gives, for \(0<r\le \frac{R}{32}\),
\begin{equation*}
 (cD_p(r)-C)\log 4-C
 \le \log\frac{M_p(R)}{M_p(R/8)}.
\end{equation*}
Thus, it suffices to prove
\begin{equation*}
 \sup_{p\in\mathcal K}\log\frac{M_p(R)}{M_p(R/8)}
 \le C(1+\sqrt{\lambda}).
\end{equation*}

\medskip\noindent\emph{Step 2. Comparison between neighboring centers.}
By \eqref{eq:moser} and a finite covering, $u\in L^\infty(\Omega)$.
Normalize \(\|u\|_{L^\infty(\Omega)}=1\). Since
\(h(x,t)=e^{\sqrt{\lambda}t}u(x)\), the coordinate change and reflection give
\begin{equation*}
 |v|\le L:=e^{3\sqrt{\lambda}}\qquad(|t|<3).
\end{equation*}
Hence
\begin{equation*}
 M_q(R)\le L\qquad(q\in\mathcal K).
\end{equation*}
Let $B_*(q,t)$ denote the $d_*$-ball of radius $t$ centered at $q$.
For small \(R\), the ellipticity and coordinate bounds give a uniform
\(\Lambda\ge1\) such that
\begin{equation*}
 B_*\left(q,\frac{t}{\Lambda}\right)\subset \E_q(t)\subset B_*(q,\Lambda t)
 \qquad(q\in\mathcal K,\ 0<t\le R).
\end{equation*}
Choose the smallest integer \(k\ge1\) such that
\(2^k\ge\Lambda(\Lambda+1)\), and set
\begin{equation*}
 \delta=2^{-k}R/4.
\end{equation*}
If \(d_*(p,q)\le\delta\), then
\begin{equation*}
 \E_p(\delta)\subset B_*(q,(\Lambda+1)\delta)
              \subset \E_q(2^k\delta)=\E_q(R/4).
\end{equation*}
Apply \eqref{eq:three} at \(q\) with radii \(2^j\delta\),
\(0\le j<k\). Since \(8(2^j\delta)\le R\), iteration gives
\begin{align*}
 \frac{M_p(\delta)}{L}\le\frac{M_q(R/4)}{L}
 \le C_0\left(\frac{M_q(\delta)}{L}\right)^\beta,\qquad
 \beta=\vartheta^k\in(0,1),
\end{align*}
where \(C_0\ge1\) and \(\beta\) depend only on the fixed geometry.

\medskip\noindent\emph{Step 3. Propagation along a finite chain.}
Choose \(x_*\in\Omega\) with \(|u(x_*)|\ge1/2\) and put \(p_*=(x_*,0)\)
on the original sheet. Since \(\mathcal K\) is compact and connected,
every \(p\in\mathcal K\) can be joined to \(p_*\) by a chain satisfying
\begin{align*}
 p_0=p_*,\ldots,p_J=p,\qquad p_j\in\mathcal K,\qquad 
 d_*(p_j,p_{j+1})&\le\delta\qquad(0\le j<J),
 \end{align*}
 and
 \begin{align*}
J\le J_0(n,\Omega).
\end{align*}
Since \(M_{p_*}(\delta)\ge1/2\), Step~2 implies
\(M_{p_j}(\delta)>0\) for every \(j\). Set
\begin{equation*}
 b_j=\log\frac{L}{M_{p_j}(\delta)}.
\end{equation*}
Step~2 also yields
\begin{align*}
 b_0\le\log(2L),\qquad 
 b_{j+1}\le\beta^{-1}(b_j+\log C_0)\qquad(0\le j<J).
\end{align*}
Thus
\begin{align*}
 b_J&\le\beta^{-J}\log(2L)
       +(\log C_0)\sum_{\ell=1}^J\beta^{-\ell}\\
    &\le C(n,\Omega)(1+\sqrt{\lambda}).
\end{align*}
Finally, \(\delta\le R/8\) and \(M_p(R)\le L\), so
\begin{equation*}
 \log\frac{M_p(R)}{M_p(R/8)}
 \le\log\frac{L}{M_p(\delta)}=b_J.
\end{equation*}
Step~1 proves \eqref{eq:global} with \(r_1=R/32\).
The radii and \(J_0\) depend only on \(n,\Omega\). The constants in
\eqref{eq:power} and \eqref{eq:three} are uniform in \(\mu\) by
Proposition~\ref{pr:freq} and the nonnegative Robin term in the proof
of \eqref{eq:moser}.
For the statement, take $U_\alpha^0\cap\{|t|<5/4\}$ as the smaller
coordinate neighborhoods, omitting empty sets.
This completes the proof.
\end{proof}

\section{Subdivision of boundary cubes}\label{sec:cubes}

We return to the reflected coordinates \(y=(z,s)\) and write \(\Pi=\{s=0\}\).
Fix a smaller boundary coordinate neighborhood $U_0\Subset U$ from
Proposition~\ref{pr:global}.
A boundary cube $Q$ has sides parallel to the coordinate axes, center on $\Pi$,
and side length $\ell(Q)$. Write $Q^+=Q\cap\{s>0\}$.
Fix $K_0>1$ sufficiently large in terms of $d$, ellipticity, and the coordinate bounds.
We call a cube $Q\subset U_0$ admissible if
\begin{equation*}
 K_0\ell(Q)\le\min\{r_1,r_0/4\},\qquad
 \overline{\E_p(2K_0\ell(Q))}\subset U\quad(p\in Q).
\end{equation*}
All root cubes below are chosen admissible.
For such cubes, define
\begin{equation}\label{eq:cubeN}
 \mathcal{N}(Q)=\sup\{D_p(r):p\in Q,\ 0<r<K_0\ell(Q)\}.
\end{equation}
Proposition~\ref{pr:global} gives
\begin{equation*}
 0\le\mathcal{N}(Q)\le C(1+\sqrt\lambda)<\infty.
\end{equation*}
Only finiteness is used in the lemmas below.
Every subcube inherits admissibility, and the definition gives
\begin{equation*}
 q\subset Q\quad\Longrightarrow\quad\mathcal{N}(q)\le \mathcal{N}(Q).
\end{equation*}
For odd $J$, subdivide $Q$ into $J^d$ equal closed cubes.
Let $\mathcal B_J(Q)$ denote the $J^{d-1}$ cubes meeting $\Pi$.

The following lemma is a version of Logunov's hyperplane lemma
\cite[Lemma~4.1]{Logunov} for the reflected Robin problem, with constants
independent of \(\mu\).

\begin{lemma}\label{lem:large}
There are constants $\mathcal{N}_0\ge1$ and $J_0$, depending only on 
the fixed chart bounds and $n$, such that, for every odd $J\ge J_0$, each admissible boundary cube $Q$ with $\mathcal{N}(Q)>\mathcal{N}_0$ contains a subcube $q\in\mathcal B_J(Q)$ satisfying
\begin{equation*}
 \mathcal{N}(q)\le \frac{\mathcal{N}(Q)}2.
\end{equation*}
\end{lemma}
\begin{proof}
Let $c_Q$ be the center of $Q$ and $\ell=\ell(Q)$.
Under $y=c_Q+\ell x$, the cube becomes $[-1/2,1/2]^d$ and
\begin{equation*}
\begin{aligned}
 \widetilde A(x)&=A(c_Q+\ell x),\qquad
 \widetilde v(x)=v(c_Q+\ell x),\qquad m=\mu\ell,\\
 \widetilde b(x)&=b(c_Q+\ell x)\quad(x\in\Pi),\\
 \widetilde D_p(r)&=D_{c_Q+\ell p}(\ell r).
\end{aligned}
\end{equation*}
Thus \eqref{eq:cubeN} is preserved, and the interface coefficient becomes $2m$.
The radius restriction in Section~\ref{sec:freq} becomes $\ell r<r_0$;
admissibility ensures it for the radii used below. The coefficient bounds
remain uniform, and the estimates are independent of $m>0$.
We suppress tildes and set
\begin{equation*}
 \mathcal{N}=\mathcal{N}(Q),\qquad M=\operatorname*{ess\,sup}_{B_{1/4}(0)}|v|>0.
\end{equation*}
Suppose, toward a contradiction, that every $q_i\in\mathcal B_J(Q)$ contains a point $p_i$ and admits a radius $r_i$ such that
\begin{equation*}
 0<r_i<K_0/J,\qquad D_{p_i}(r_i)>\mathcal{N}/2.
\end{equation*}

By uniform ellipticity, choose small $\eta,R>0$ so that, for all sufficiently large $J$,
\begin{equation*}
 \E_{p_i}(R)\subset B_{1/4}(0)
\end{equation*}
whenever the tangential base of $q_i$ meets the projection of $B_{2\eta}(0)$.
Since $|(p_i)_d|\le1/(2J)$, we can choose $L_1>4K_0$ uniformly so that
$\E_{p_i}(L_1/J)$ contains the column over that base with $|s|\le6/J$.
For all sufficiently large $J$,
\begin{equation*}
 4r_i<L_1/J,\qquad 2L_1/J<R,\qquad
 \log\frac{RJ}{2L_1}\ge\frac{\log J}{2},
\end{equation*}
so \eqref{eq:power} with $s=L_1/J$ gives, after increasing $\mathcal N_0$ if needed,
\begin{equation}\label{eq:strip}
 \operatorname*{ess\,sup}_{B_{2\eta}\cap\{|s|\le6/J\}}|v|
 \le\varepsilon M,\qquad \varepsilon=CJ^{C-c\mathcal{N}}.
\end{equation}

Choose a smooth cutoff $0\le\chi(s)\le1$ satisfying
\begin{equation*}
 \chi=0\quad(s\le J^{-1}),\qquad
 \chi=1\quad(s\ge2J^{-1}),\qquad |\chi'|\le CJ.
\end{equation*}
Let $\cL=\dv(A\nabla)$ on $B_\eta$. Caccioppoli's inequality with a cutoff supported in $B_{2\eta}\cap\{|s|<6/J\}$ gives
\begin{equation*}
 \norm{\nabla v}_{L^2(B_\eta\cap\{1/J<s<2/J\})}\le CJ\varepsilon M .
\end{equation*}
Since $\chi$ vanishes near the interface,
\begin{align*}
 f=\cL(\chi v)&=\dv(vA\nabla\chi)+A\nabla v\cdot\nabla\chi,\\
 \norm{f}_{H^{-1}(B_\eta)}&\le CJ^2\varepsilon M.
\end{align*}
Let $w\in H^1_0(B_\eta)$ solve $\cL w=f$. Ellipticity gives
\begin{equation*}
 \norm{w}_{H^1(B_\eta)}\le CJ^2\varepsilon M.
\end{equation*}
Then $g=\chi v-w$ satisfies $\cL g=0$. Choose the thresholds so that $J^2\varepsilon\le1$. Thus
\begin{equation*}
 \norm{g}_{L^2(B_\eta)}\le CM,\qquad
 \norm{g}_{L^2(B_-)}\le CJ^2\varepsilon M ,
\end{equation*}
where $B_-\Subset B_{3\eta/4}\cap\{s<0\}$ is a fixed ball.
Estimate \eqref{eq:moser} gives the corresponding supremum bound on a smaller
concentric ball. Connect this ball to a finite cover of $B_{\eta/2}$ by
finite chains in $B_{3\eta/4}$. Choose their radii so that all enlarged
ellipsoids used in \eqref{eq:moser} and \eqref{eq:three} lie in $B_\eta$.
The number of steps depends only on the fixed coefficient bounds and $\eta$.
Applying \eqref{eq:three} to $g$ at each step gives, for a fixed $\sigma\in(0,1)$,
\begin{equation*}
 \norm{g}_{L^2(B_{\eta/2})}\le C(J^2\varepsilon)^\sigma M .
\end{equation*}
For $s>0$, use \eqref{eq:strip} in the identity
\begin{equation*}
 v=g+w+(1-\chi)v.
\end{equation*}
Evenness gives the same $L^2$ bound below $\Pi$. Local boundedness gives
\begin{equation*}
 \operatorname*{ess\,sup}_{B_{\eta/4}}|v|\le C(J^2\varepsilon)^\sigma M.
\end{equation*}
By uniform ellipticity, choose $a>0$ and an integer $L_\eta\ge1$ such that
\begin{equation*}
 \E_0(a)\subset B_{\eta/4},\qquad
 B_{1/4}\subset\E_0(2^{L_\eta}a),\qquad
 2^{L_\eta-1}a<K_0.
\end{equation*}
These choices depend only on $\eta$ and the ellipticity bounds.
Iterating \eqref{eq:cubeN} at the origin gives
\begin{equation*}
 M\le M_0(2^{L_\eta}a)\le e^{L_\eta\mathcal N}M_0(a)
 \le e^{L_\eta\mathcal N}\operatorname*{ess\,sup}_{B_{\eta/4}}|v|.
\end{equation*}
Consequently, for fixed $C\ge1$ and $c,C_\eta>0$,
\begin{equation*}
 1\le C e^{C_\eta \mathcal{N}}J^{C-c\sigma \mathcal{N}}.
\end{equation*}
Further increase $\mathcal{N}_0$ to satisfy all preceding requirements and
\begin{equation*}
 C-c\sigma\mathcal{N}\le-c\sigma\mathcal{N}/2
 \qquad(\mathcal{N}>\mathcal{N}_0).
\end{equation*}
Then choose $J_0$ sufficiently large to satisfy all preceding restrictions and
\begin{equation*}
 C_\eta-\frac{c\sigma}{2}\log J_0
 <-\frac{\log(2C)}{\mathcal N_0}.
\end{equation*}
For every $\mathcal N>\mathcal N_0$ and $J\ge J_0$, this gives
\begin{equation*}
\begin{aligned}
 1&\le C e^{C_\eta\mathcal N}J^{C-c\sigma\mathcal N}\\
  &\le C\exp\!\left[\left(C_\eta-\frac{c\sigma}{2}\log J_0\right)
       \mathcal N\right]<\frac12,
\end{aligned}
\end{equation*}
a contradiction.
\end{proof}

\begin{lemma}\label{lem:small}
For every $\mathcal{N}_0<\infty$, there exist $\ell_0>0$ and $J_1$ such that every admissible boundary cube $Q$ with $\ell(Q)\le\ell_0$ and $\mathcal{N}(Q)\le\mathcal{N}_0$ has, for every odd $J\ge J_1$, a subcube $q\in\mathcal B_J(Q)$ satisfying
\begin{equation*}
 \{v=0\}\cap q^+=\varnothing .
\end{equation*}
The choices of $\ell_0$ and $J_1$ are uniform for $\mu>0$.
\end{lemma}
\begin{proof}
Suppose the conclusion fails. Then there are admissible cubes $Q_j$, odd integers
$J_j$, and parameters $\mu_j>0$ with corresponding reflected lifts such that
\begin{equation*}
 \ell_j=\ell(Q_j)\le j^{-1},\qquad J_j\ge j,\qquad
 \mathcal{N}(Q_j)\le\mathcal{N}_0,
\end{equation*}
and every $q\in\mathcal B_{J_j}(Q_j)$ contains a zero in $q^+$. After passing to a subsequence, use a single fixed reflected chart and transport each $Q_j$ to the unit cube. Denote the transported coefficients and function by $A_j,b_j,v_j$, and set $m_j=\mu_j\ell_j$. After passing to a further subsequence,
\begin{equation}\label{eq:blow}
 \begin{gathered}
 A_j\to A_*,\quad b_j\to b_*,\quad
 \norm{\nabla A_j}_\infty+\norm{\nabla' b_j}_\infty\le C\ell_j,\\
 (A_j)_{d\alpha}(z,0)=0\quad(\alpha<d),\qquad
 m_j\to m_*\in[0,\infty].
 \end{gathered}
\end{equation}
The coefficient convergence is uniform on fixed compact subsets of the
transported coordinate neighborhood and its interface, respectively.
Here $A_*$ is a constant positive definite block diagonal matrix, and $b_*>0$ is constant. On the upper side,
\begin{equation}\label{eq:upperweak}
 \int_{s>0} A_j\nabla v_j\cdot\nabla\psi
   +m_j\int_{s=0}b_jv_j\psi=0
\end{equation}
for every test function $\psi$ obtained by restricting a $C_c^\infty$ function on the full transported chart to its upper side, with unrestricted trace on $\Pi$.

Normalize the functions so that
\begin{equation*}
 \operatorname*{ess\,sup}_{B_{1/4}}|v_j|=1.
\end{equation*}
Uniform ellipticity and finitely many concentric ellipsoid doublings in
\eqref{eq:cubeN} give
\begin{equation*}
 \operatorname*{ess\,sup}_{B_{1/2}}|v_j|\le M_0=C(\mathcal{N}_0).
\end{equation*}
Caccioppoli's inequality applied to \eqref{eq:upperweak} gives, for every $r<1/2$,
\begin{equation*}
 \int_{\Bplus_r}|\nabla v_j|^2 +m_j\int_{\Pi\cap B_r}v_j^2\le C_r M_0^2 .
\end{equation*}
Restricting to $B_{3/8}^+$ and passing to a subsequence gives
\begin{equation*}
 v_j\rightharpoonup v_*\quad\text{in }H^1(B_{3/8}^+),\qquad
 v_j\to v_*\quad\text{in }L^2(B_{3/8}^+).
\end{equation*}
Interior elliptic H\"older estimates also give locally uniform convergence in the open half-ball. The traces converge weakly in $L^2$ on compact subsets of the flat disk. The limit is nonzero: the cutoff iteration used in \eqref{eq:moser}, applied with the fixed radii $1/4$ and $3/8$, and evenness give
\begin{equation*}
 1\le C\norm{v_j}_{L^2(B_{3/8}^+)}.
\end{equation*}

The limit satisfies
\begin{equation*}
 \dv(A_*\nabla v_*)=0\quad\text{in }B_{3/8}^+.
\end{equation*}
If $m_*<\infty$, passing to the limit in \eqref{eq:upperweak} gives
\begin{equation}\label{eq:limitRobin}
 (A_*)_{dd}\partial_s v_*=m_* b_* v_*\quad\text{on }\Pi .
\end{equation}
If $m_*=\infty$, the energy bound gives, for every disk
$D'\Subset\Pi\cap B_{3/8}$,
\begin{equation*}
 \norm{\operatorname{Tr}v_j}_{L^2(D')}^2
 \le C_{D'}m_j^{-1}\longrightarrow0.
\end{equation*}
Consequently,
\begin{equation*}
 v_*=0\quad\text{on }\Pi.
\end{equation*}
In either case, $v_*$ is smooth up to every smaller flat disk. For \eqref{eq:limitRobin}, tangential difference quotients of every order satisfy the same constant-coefficient equation and boundary condition. Iterated local energy estimates bound their first derivatives in $L^2$, and the equation gives successive normal derivatives. In the Dirichlet case, odd reflection applies because $A_*$ is block diagonal.

If $m_*<\infty$, the trace cannot vanish identically on an open disk: otherwise \eqref{eq:limitRobin} also gives
\begin{equation*}
 (A_*)_{dd}\partial_s v_*=0
\end{equation*}
there. Extension by zero across the disk would then solve the constant-coefficient equation weakly, and analyticity would force $v_*\equiv0$. If $m_*=\infty$, the same argument shows that $\partial_s v_*$ cannot vanish identically on any open disk. After changing sign if necessary, choose concentric disks $U'\Subset U$ in the flat boundary of the half-ball and constants $c_*,H_0>0$ such that
\begin{equation*}
 \overline U\times(0,H_0]\subset B_{3/8}^+
\end{equation*}
and
\begin{equation}\label{eq:positive-top}
 v_*(z,H)\ge c_* H\qquad(z\in\overline U,\ 0<H\le H_0).
\end{equation}
For $m_*<\infty$, this follows from a strictly positive trace on $\overline U$. For $m_*=\infty$, it follows from zero trace and a strictly positive inward normal derivative there.

Fix $R>0$ such that $\overline{B'(z_0,R)}\subset U$ for every $z_0\in U'$, and define
\begin{equation*}
 P_{z_0}(z,s)=c s+K s^2-B|z-z_0|^2 .
\end{equation*}
Choose $c$ and $B$ such that
\begin{equation*}
 0<c<c_*/4,\qquad BR^2>M_0+1.
\end{equation*}
By uniform ellipticity, choose $K$ so that
\begin{equation*}
 2K(A_j)_{dd}-2B\sum_{\alpha<d}(A_j)_{\alpha\alpha}\ge 2
\end{equation*}
throughout the patch. Finally, choose $H$ such that
\begin{equation*}
 0<H<H_0,\qquad KH<c_*/4,\qquad cH+KH^2<1.
\end{equation*}
On the cylinder $|z-z_0|<R$, $0<s<H$, equation \eqref{eq:blow} gives, uniformly in $z_0$ and for all sufficiently large $j$,
\begin{align*}
 \dv(A_j\nabla P_{z_0})
 &=2K(A_j)_{dd}-2B\sum_{\alpha<d}(A_j)_{\alpha\alpha}
                +(\dv A_j)\cdot\nabla P_{z_0}\ge0,\\
 -e_d\cdot A_j\nabla P_{z_0}+m_j b_j P_{z_0}
 &=-c(A_j)_{dd}-m_j b_j B|z-z_0|^2\le0
                       \qquad(s=0).
\end{align*}
On the lateral and top boundaries, respectively, we have
\begin{align*}
 P_{z_0}&\le-M_0\le v_j,\\
 P_{z_0}&\le c_*H/2\le v_j,
\end{align*}
where the second line follows from \eqref{eq:positive-top} and interior uniform
convergence at the fixed height $H>0$. Set
\begin{equation*}
 C_{z_0}=B'(z_0,R)\times(0,H),\qquad
 w=(P_{z_0}-v_j)_+\quad\text{in }C_{z_0}.
\end{equation*}
Extend $w$ by zero across the lateral and top boundaries, where its trace vanishes.
By density, it is an admissible test function with unrestricted trace at $s=0$.
The subsolution inequality and \eqref{eq:upperweak} give
\begin{equation*}
 \int_{C_{z_0}} A_j\nabla w\cdot\nabla w
 +m_j\int_{B'(z_0,R)}b_j w(z,0)^2\le0.
\end{equation*}
Thus $w=0$. Interior continuity gives $P_{z_0}\le v_j$ pointwise in $C_{z_0}$.
In particular,
\begin{equation*}
 v_j(z_0,s)\ge cs+Ks^2>0\qquad (z_0\in U',\ 0<s<H).
\end{equation*}
All choices are independent of $j$ and uniform in $z_0\in U'$.
For large $j$, choose a closed tangential grid cube $q'_j$ such that
$\overline{q'_j}\subset U'$ and $1/(2J_j)<H$.
The corresponding middle cube satisfies
\begin{equation*}
 q_j^+=q'_j\times(0,1/(2J_j)]\subset U'\times(0,H).
\end{equation*}
Hence $v_j>0$ on $q_j^+$, contradicting the assumed zero in every middle upper half.
\end{proof}

\section{Nodal measure}\label{sec:measure}

\begin{proof}[Proof of Theorem~\ref{thm:main}]
Let $Z(f)=\{x:f(x)=0\}$ denote the zero set of $f$.
Fix an odd $J\ge\max(J_0,J_1)$ from Lemmas~\ref{lem:large} and \ref{lem:small} for the same $\mathcal{N}_0$.
For each admissible boundary cube $Q$, set
\begin{equation*}
 W(Q)=(1+\mathcal{N}(Q))\ell(Q)^{d-1},\qquad
 U(Q)=Q^+\setminus\bigcup_{q\in\mathcal B_J(Q)}q^+ .
\end{equation*}
Choose each boundary root $Q$ so that
\begin{equation*}
 \ell(Q)\le\ell_0,\qquad K_0\ell(Q)\le r_1.
\end{equation*}

\medskip\noindent\emph{Step 1. Away from the boundary.}
Since $h$ is harmonic in $D$, we first establish
\begin{equation}\label{eq:pay}
 \Ha^{d-1}\big(Z(h)\cap\Phi(U(Q))\big)\le C_J W(Q),
\end{equation}
where $C_J$ depends only on $J$, $d$ and the coordinate bounds.
Indeed, since
\begin{equation*}
 U(Q)\subset\left\{s\ge\frac{\ell(Q)}{2J}\right\}
\end{equation*}
and $\Phi$ is bi-Lipschitz, we can cover $\Phi(U(Q))$ by at most $C_J$ balls $B(x,r)$. Their $64$-fold enlargements lie in the original chart, and
\begin{equation*}
 r=c_J\ell(Q),\qquad x=\Phi(p),\quad p\in Q^+,\qquad
 \overline{B(x,64r)}\subset D.
\end{equation*}
The same balls cover the image of the layer's closure away from the interface. Uniform comparability gives
\begin{equation*}
 \E_p(c r)\subset\Phi^{-1}(B(x,r)),\qquad
 \Phi^{-1}(B(x,64r))\subset \E_p(C\,64 r).
\end{equation*}
Decrease $c_J$ so that every radius in this comparison is admissible in \eqref{eq:cubeN}. Although the larger ellipsoid may meet the reflected side, finitely many doublings at $p$ give
\begin{equation*}
 \log\frac{\sup_{B(x,64r)}|h|}{\sup_{B(x,r)}|h|}
 \le C\mathcal{N}(Q).
\end{equation*}
For any ball $B(x,r)$ with $\overline{B(x,64r)}\subset D$, the interior nodal estimate of Donnelly and Fefferman \cite{DF} gives
\begin{equation}\label{eq:analytic}
 \Ha^{d-1}(Z(h)\cap B(x,r))
 \le C_d r^{d-1}\left(1+\log\frac{\sup_{B(x,64r)}|h|}{\sup_{B(x,r)}|h|}\right).
\end{equation}
Summing over the covering balls proves \eqref{eq:pay}.

\medskip\noindent\emph{Step 2. Near the boundary.}
Call a middle cube active if its upper half meets the zero set, and subdivide only active cubes. If $\mathcal{N}(Q)>\mathcal{N}_0$, Lemma~\ref{lem:large} gives one middle child with index at most $\mathcal{N}(Q)/2$; every child has index at most $\mathcal{N}(Q)$. If $\mathcal{N}(Q)\le\mathcal{N}_0$, Lemma~\ref{lem:small} gives an inactive middle child. Since $\#\mathcal B_J(Q)=J^{d-1}$ and $\mathcal{N}_0\ge1$, both cases yield
\begin{equation}\label{eq:contraction}
 \sum_{\substack{q\in\mathcal B_J(Q)\\ q\ {\rm active}}}W(q)
    \le \left(1-\frac1{4J^{d-1}}\right)W(Q).
\end{equation}
At depth $k$, the remaining upper halves lie in
\begin{equation*}
 0<s\le\frac{\ell(Q)}{2J^k}.
\end{equation*}
Thus every interior zero belongs to a layer in \eqref{eq:pay} at some finite depth. Summing \eqref{eq:pay} over the generations and using \eqref{eq:contraction}, we obtain
\begin{equation}\label{eq:local}
 \Ha^{d-1}\big(Z(h)\cap\Phi(Q^+)\big)\le 4C_JJ^{d-1}W(Q).
\end{equation}

We cover $\Omega\times[-1,1]$ by finitely many fixed sets $\Phi(Q^+)$ and balls $B$ satisfying $64B\Subset D$.
Choose the interior balls so that each $64B$ lies in one interior coordinate
neighborhood and $32r(B)\le r_1$.
By \eqref{eq:local}, \eqref{eq:analytic} and Proposition~\ref{pr:global}, we obtain
\begin{equation*}
 \Ha^n\big(Z(h)\cap(\Omega\times(-1,1))\big)\le C(n,\Omega)(1+\sqrt\lambda).
\end{equation*}
Set $Z_\Omega(u)=\{x\in\Omega:u(x)=0\}$. Since $h$ is harmonic, $u=h(\cdot,0)$ is analytic in $\Omega$. Its zero set is countably $(n-1)$-rectifiable by real-analytic stratification. The identity
\begin{equation*}
 Z(h)\cap(\Omega\times(-1,1))=Z_\Omega(u)\times(-1,1)
\end{equation*}
and the area formula on graph pieces give
\begin{equation*}
 \Ha^{n}\big(Z_\Omega(u)\times(-1,1)\big)=2\Ha^{n-1}(Z_\Omega(u)).
\end{equation*}
First Robin eigenfunctions have no interior zeros. For every other eigenvalue, the min--max principle on $H^1(\Omega)$ gives
\begin{equation*}
 \lambda\ge\lambda_2^{\rm Rob}(\mu)\ge\lambda_2^{\rm Neu}(\Omega)>0 .
\end{equation*}
Hence
\begin{align*}
 \Ha^{n-1}(Z_\Omega(u))
 \le C(n,\Omega)(1+\sqrt\lambda)
 \le C(n,\Omega)\sqrt\lambda.
\end{align*}
This completes the proof of Theorem~\ref{thm:main}.
\end{proof}


\begin{thebibliography}{99}

\bibitem{Almgren}
F. J. Almgren, Jr.,
Dirichlet's problem for multiple valued functions and the regularity of mass minimizing integral currents,
in Minimal submanifolds and geodesics, M. Obata (ed.),
North-Holland, Amsterdam, 1979, pp.~1--6.

\bibitem{Ariturk}
S. Ariturk,
Lower bounds for nodal sets of Dirichlet and Neumann eigenfunctions,
Comm. Math. Phys. \textbf{317} (2013), no.~3, 817--825.

\bibitem{CY}
X. Chen and X. Yang,
The sharp measure upper bound of the nodal sets of Neumann Laplace eigenfunctions on $C^{1,1}$ domains,
Preprint, arXiv:2412.16911 (2024).

\bibitem{DO}
D. Danielli and R. Ognibene,
On a weighted two-phase boundary obstacle problem,
Indiana Univ. Math. J. \textbf{72} (2023), 1627--1666.

\bibitem{Decio}
S. Decio,
Hausdorff measure bounds for nodal sets of Steklov eigenfunctions,
Anal. PDE \textbf{17} (2024), 1237--1259.

\bibitem{DF}
H. Donnelly and C. Fefferman,
Nodal sets of eigenfunctions on Riemannian manifolds,
Invent. Math. \textbf{93} (1988), 161--183.

\bibitem{DFsurface}
H. Donnelly and C. Fefferman,
Nodal sets for eigenfunctions of the Laplacian on surfaces,
J. Amer. Math. Soc. \textbf{3} (1990), no.~2, 333--353.

\bibitem{DFboundary}
H. Donnelly and C. Fefferman,
Nodal sets of eigenfunctions: Riemannian manifolds with boundary,
in Analysis, et cetera, P. H. Rabinowitz and E. Zehnder (eds.),
Academic Press, Boston, MA, 1990, pp.~251--262.

\bibitem{Faz}
S. Fazliani,
Hausdorff measure bound for the nodal sets of Neumann Laplace eigenfunctions,
Preprint, arXiv:2311.09686 (2023, revised 2024).

\bibitem{GL1}
N. Garofalo and F.-H. Lin,
Monotonicity properties of variational integrals, $A_p$ weights and unique continuation,
Indiana Univ. Math. J. \textbf{35} (1986), 245--268.

\bibitem{GL2}
N. Garofalo and F.-H. Lin,
Unique continuation for elliptic operators: a geometric-variational approach,
Comm. Pure Appl. Math. \textbf{40} (1987), no.~3, 347--366.

\bibitem{HS}
R. Hardt and L. Simon,
Nodal sets for solutions of elliptic equations,
J. Differential Geom. \textbf{30} (1989), no.~2, 505--522.

\bibitem{LW}
Z. Li and W. Wang,
Quantitative unique continuation for Robin boundary value problems on $C^{1,1}$ domains,
Indiana Univ. Math. J. \textbf{72} (2023), 1429--1460.

\bibitem{Lin}
F.-H. Lin,
Nodal sets of solutions of elliptic and parabolic equations,
Comm. Pure Appl. Math. \textbf{44} (1991), 287--308.

\bibitem{LTY}
F. Liu, L. Tian and X. Yang,
Measure upper bounds of nodal sets of Robin eigenfunctions,
Math. Z. \textbf{306} (2024), Paper No.~14.

\bibitem{Logunov}
A. Logunov,
Nodal sets of Laplace eigenfunctions: polynomial upper estimates of the Hausdorff measure,
Ann. of Math. (2) \textbf{187} (2018), no.~1, 221--239.

\bibitem{LM}
A. Logunov and E. Malinnikova,
Nodal sets of Laplace eigenfunctions: estimates of the Hausdorff measure in dimensions two and three,
in 50 Years with Hardy Spaces, Oper. Theory Adv. Appl., vol.~261,
Birkh\"auser/Springer, Cham, 2018, pp.~333--344.

\bibitem{LMNN}
A. Logunov, E. Malinnikova, N. Nadirashvili and F. Nazarov,
The sharp upper bound for the area of the nodal sets of Dirichlet Laplace eigenfunctions,
Geom. Funct. Anal. \textbf{31} (2021), 1219--1244.

\bibitem{PW}
L. E. Payne and H. F. Weinberger,
New bounds for solutions of second order elliptic partial differential equations,
Pacific J. Math. \textbf{8} (1958), 551--573.

\bibitem{Zhu}
J. Zhu,
Boundary doubling inequality and nodal sets of Robin and Neumann eigenfunctions,
Potential Anal. \textbf{59} (2023), 375--407.

\end{thebibliography}
\end{document}